\documentclass[11pt]{article}

    \usepackage{amsthm}
    \usepackage{amsmath}
    \usepackage{amssymb}
    \usepackage[margin=1in]{geometry}
    \usepackage{enumerate}
    \usepackage{hyperref}
    \usepackage{mathrsfs}
    \usepackage{color}
    \usepackage{bm}

\title{Mixing and Lyapunov Exponents for Alternating Shear Flows}
\author{Alex Blumenthal%
	\thanks{School of Mathematics,
		Georgia Institute of Technology,
		Atlanta, Georgia, USA.\protect\newline
		Email: \texttt{ablumenthal6@gatech.edu}\protect\newline
		A.B. was supported by National Science Foundation grant
		DMS-2237360 and a Sloan Fellowship.}
	and Weili Zhang%
	\thanks{Department of Mathematical Sciences,
		Tsinghua University, Beijing 100084, China.\protect\newline
		Email: \texttt{zhangweili@amss.ac.cn}\protect\newline
		W.Z. was supported by China Postdoctoral Science Foundation
		grant 2026M801815 and by the New Cornerstone Investigator
		Program led by Jinxin Xue.}}

\date{\today}

    \newtheorem{theorem}{Theorem}
    \newtheorem{corollary}[theorem]{Corollary}
    \newtheorem{lemma}[theorem]{Lemma}
    \newtheorem{proposition}[theorem]{Proposition}

    \theoremstyle{definition}
    
    \newtheorem{definition}[theorem]{Definition}
    \newtheorem{remark}[theorem]{Remark}
    \newtheorem{assumption}[theorem]{Assumption}
    \newtheorem{claim}[theorem]{Claim}

\newcommand{\C}{\mathbb{C}}

\newcommand{\N}{\mathbb{N}}
\renewcommand{\P}{\mathbb{P}}
\newcommand{\R}{\mathbb{R}}

\newcommand{\Z}{\mathbb{Z}}

\newcommand{\Bc}{\mathcal{B}}
\newcommand{\Fc}{\mathcal{F}}
\newcommand{\Hc}{\mathcal{H}}

\renewcommand{\Hc}{\mathcal{H}}
\newcommand{\Oc}{\mathcal{O}}

\newcommand{\e}{\epsilon}

\newcommand{\Id}{\operatorname{Id}}
\newcommand{\dist}{\operatorname{dist}}

\newcommand{\T}{\mathbb T}

\newcommand{\Leb}{\operatorname{Leb}}

\newcommand{\uo}{{\underline{\omega}}}

\newcommand{\bF}{{\bf F}}

\begin{document}

\maketitle

\begin{abstract}
We study the relationship between Lagrangian stretching and mixing of passive scalars for a class of random alternating shear flows on $\mathbb T^2$ of Pierrehumbert type. For shear profiles drawn from an arbitrary finite family of nonconstant trigonometric polynomials, we prove that the top Lyapunov exponent of the Lagrangian flow is asymptotic to $2\log A$ as the shear amplitude $A$ tends to infinity. This asymptotic holds even when the randomness introduced into the shear amplitudes is stretched exponentially small in $A$. Our estimates accommodate the presence of almost-sure neutral fixed points, near which mixing can be exceedingly slow. In particular, we exhibit flows with arbitrarily large Lyapunov exponents for which the $H^{-1}$ norm of a generic smooth mean-zero passive scalar is bounded from below by a constant times $t^{-2}$, uniformly over all noise realizations. These examples illustrate how rapid formation of small scales can coexist with slow depletion of large scales.
\end{abstract}
\noindent\textit{2020 Mathematics Subject Classification.}
Primary 37H15; Secondary 37D25, 37A25, 37N10.

\section{Introduction} \label{sec:intro} 


Let $u=u(t,x)$ be a spatially regular,
incompressible vector field on the periodic domain $\Omega=\T^d$, $d\geq 2$,
and consider a mean-zero passive scalar $g_t=g(t,\cdot)$ solving
\[
    \partial_t g_t+u\cdot\nabla g_t=0,
    \qquad \int_\Omega g_0\,dx=0.
\]
If $\varphi^t$ denotes the Lagrangian flow generated by $u$, then the method of
characteristics gives $g_t=g_0\circ(\varphi^t)^{-1}$.

Let $\| \cdot \|_{H^s}$ denote the usual homogeneous Sobolev norm.  A direct computation using
incompressibility gives
\begin{align*}
    \|g_t\|_{H^1}^2
    =\int_\Omega\left|(D_x\varphi^t)^{-\top}\nabla_x g_0\right|^2\,dx.
\end{align*}
Thus growth of $\|g_t\|_{H^1}$ is tied to growth of the time-$t$ Jacobians
$D_x\varphi^t$, directly relating small-scale formation to shear-straining in
the fluid.  When exponential growth of the Jacobian is present, it is natural to assess this growth with the  Lyapunov exponent
\begin{align}
    \lambda_1(x)=\limsup_{t\to\infty}\frac1t\log|D_x\varphi^t| \, , 
\end{align}
connected to $H^1$ growth as above since 
$|D_x\varphi^t|=|(D_x\varphi^t)^{-\top}|$ by incompressibility {when $d=2$}.  In this way, the amplitude of the Lyapunov exponent is one way of measuring the formation of small scales in passive scalars. 

On the other hand, evacuation of all large scales, or low Fourier modes, can be 
measured by decay in negative Sobolev norms.  The $H^{-1}$ norm is the $L^2$
dual of the $H^1$ norm:
\[
    \|g\|_{H^{-1}}
    =\sup_{\|h\|_{H^1}\leq 1}\int_\Omega gh\,dx,
\]
with $H^{-k}$ defined analogously.  By incompressibility, 
\begin{align}
    \int_\Omega g_t(x)h(x)\,dx
    =\int_\Omega g_0(x)h\circ\varphi^t(x)\,dx.
\end{align}
Since $g_0$ has mean zero, the quantity on the right is the covariance of
$g_0(X)$ and $h\circ\varphi^t(X)$ when $X$ is uniformly distributed on
$\T^d$.  In this sense, $H^{-1}$ decay is a form of decay of correlations: the
long-time Lagrangian trajectories forget their initial positions.

\paragraph{$H^1$ blowup vs. $H^{-1}$ decay.}{For $g_0\not\equiv 0$,} decay of $\|g_t\|_{H^{-1}}$ implies blow up of $\|g_t\|_{H^1}$, but the converse is false. 
Indeed, growth of the $H^1$ norm has to do with the strength of shear straining \emph{somewhere} in the fluid domain, and is compatible with the existence of regions of the domain where shear straining is relatively weak and the depletion of large scales is slow. 

The purpose of this paper is to provide a stark illustration of the independence of $H^1$ growth and $H^{-1}$ decay for a natural class of random alternating shear flows
on $\T^2$ related to the Pierrehumbert model. We exhibit below 
models with arbitrarily large Lyapunov exponent, and hence rapid formation of
small scales, which are allowed to admit almost sure neutral fixed points. In the vicinity of these fixed points, $H^{-1}$ decay of scalars is bounded from below polynomially in time -- an extreme instance in which strong $H^1$ blowup is accompanied by comparatively very slow $H^{-1}$ decay.



\subsection{Statement of Results}

We consider alternating shear flows of Pierrehumbert type with suitably
nondegenerate shear profiles. Strong shear-induced straining is realized in
the large-amplitude regime, while randomness is introduced through the choice
of shear profile and amplitude at each step.

\subsubsection*{Setup and Assumptions}

Write $(x, y) \in \T^2$. For $i \in \Z_{\geq 1}$, {we} consider alternating shear flows of the form\footnote{As-presented, these are discontinuous in time; straightforward to render as continuous-in-time.} 
\begin{align}\label{eq:formVectorField1}
    u(t, x,y) = \begin{cases}
        \begin{pmatrix}
            0 \\2 a_{2i-1} f_{2i-1}(x)
        \end{pmatrix} & t \in [i-1 , i - 1/2) \\ 
        \begin{pmatrix}
            2 a_{2i } f_{2i }(y) \\ 0 
        \end{pmatrix} & t \in [i - 1/2, i ) 
    \end{cases}
\end{align}
Here, $(f_{i})$ is a sequence of maps $\T \to \R$, representing the \emph{shear profiles} applied in the relevant time window; at times $t \in [i-1, i - 1/2)$, we shear vertically with the horizontal coordinate $x$ fixed, and at times $t \in [i - 1/2, i )$ we shear horizontally with the vertical $y$ coordinate fixed. The parameters $(a_{i})$ are to be viewed as \emph{amplitudes} of the relevant shear steps.\footnote{The factors of 2 in \eqref{eq:formVectorField1} account for the fact that the shears are applied for $1/2$ time each.}
{The Lagrangian flow $\varphi^t : \T^2 \to \T^2, t \geq 0$ is defined as
\[\frac{d}{dt} \varphi^t(x,y) = u(t, \varphi^t(x,y)) \,. \]
} 

The sequences $(f_i)$ and $(a_i)$ will be randomly sampled as follows. Below, $\mathcal{H} = \{ h_1, \dots, h_k\}$ is a fixed family of shear profiles, to be constrained further below. 

\begin{assumption}[IID profile and amplitude noise]\label{ass:noise}
    Fix $A>\e>0$. Let $(J_i,a_i)_{i\geq 1}$ be an IID sequence with common
    law
    \[
        \left(\frac{1}{k}\sum_{j=1}^k\delta_j\right)
        \otimes \operatorname{Unif}[A-\e,A+\e],
    \]
    and set \[f_i=h_{J_i} \,. \] Thus the profile and amplitude chosen at each
    half-step are independent, and the pairs $(f_i,a_i)$ are IID.
\end{assumption}

For the family of shear profiles $\mathcal{H}$, we impose the following non-degeneracy conditions. 

\begin{assumption}[Profile family]\label{ass:maps}
    Assume that $\mathcal{H} = \{ h_1, \dots, h_k\}$ consists of  nonconstant, real-valued {trigonometric polynomials}\footnote{For the purposes of this paper, a trigonometric polynomial of degree $D$ is a finite linear combination of the constant function as well as $\sin(2 \pi n x), \cos (2 \pi n x)$ as $n$ ranges over {$1, 2, \dots, D$.}} on $\T$. {Assume that there exists $D\in\N$ such that, for every}
    $j\in\{1,\dots,k\}$,
    \[
        \deg h_j\leq D \,. 
    \]
\end{assumption}

Observe that this assumption implies 
that the order of vanishing of an $h \in \mathcal{H}$ is $\leq 2D$. The same is true of the order of vanishing of $h'$, since $h'$ is also a trigonometric polynomial of degree $\leq D$. 








%

\subsubsection*{Results}

Our main result can be stated as follows. 


\begin{theorem}\label{thm:main}
    Let $u(t,x,y)$ be the random alternating shear flow defined in
    \eqref{eq:formVectorField1}, and let $\varphi^t$ be its
    Lagrangian flow. Impose Assumptions \ref{ass:noise} and \ref{ass:maps}.
    \begin{itemize}
        \item[(a)] For every $A > \e > 0$, there exists a deterministic
        constant $\lambda_1 = \lambda_1(A,\e;\Hc)$ such that
        \[
            \lambda_1
            =
            \lim_{t\to\infty}\frac{1}{t}
            \log\|D_z\varphi_\omega^t\|
        \]
        holds for $\Leb$-almost every
        $(x,y) \in \T^2$ and a.e. sample $(J_i, a_i)$. 

        \item[(b)] 
         Fix $\eta \in (0,1), \delta \in (0,\frac{1}{4D})$. Then, there exists $A_0 > 0$ with the property that for all $A \geq A_0$ and \[ A^{-\frac{1}{6} A^{\frac{1}{4D} - \delta}} \leq \epsilon \leq 1 \, , \]
        it holds that 
        \[\lambda_1 \geq 2(1 - \eta) \log A \,. \]

    \end{itemize}
\end{theorem}

Before proceeding, the following remarks are in order. 
\begin{itemize}
    \item[(a)] It is not hard to check that $\lambda_1 \leq 2 \log A $ plus an additive $A$-independent offset term; thus the lower bound in Theorem \ref{thm:main}(b) is essentially sharp. 
    \item[(b)] Stochastic agitation  of some kind -- here, that introduced from the random selection of shear amplitude -- is critical for our approach to lower bounds on Lyapunov exponents. It is remarkable however that the noise amplitude (the lower bound on $\epsilon$) is quite small relative to the shear amplitude. 
\end{itemize}



\paragraph{Slow mixing.}

We now turn to applying our main result to a system admitting an almost-sure neutral fixed point. In the notation set out above, 
we set
\[
    \mathcal{H}=\{h\}, \qquad h(x)=\cos^2(2\pi x).
\]
The point $p=(1/4,1/4)$ is then almost-surely fixed by $\varphi^t$, with $D_p\varphi^t \equiv \Id$.

\begin{theorem}\label{thm:slowMix1}
    Fix $A>\e>0$ and let $u$ be the random alternating shear flow
    corresponding to the above choice of $\mathcal{H}$.  Let
    $g_0\in C^\infty(\T^2)$ be mean zero with $g_0(p)\neq 0$, and set
    \[
g_n=g_0\circ(\varphi_\omega^n)^{-1}.
    \]
    For every $s>0$, there exists a constant $c_s(A)>0$ such that, for every
    noise realization $\omega$ and every integer $n\geq 1$,
    \[
        \|g_n\|_{H^{-s}}\geq c_s(A)n^{-(1+s)}.
    \]
    In particular,
    \[
        \|g_n\|_{H^{-1}}\geq c_1(A)n^{-2}.
    \]
\end{theorem}

\begin{remark}
    Following the approach of this paper (Section \ref{sec:mixing}), the constant $c_1(A)$ obtained in Theorem \ref{thm:slowMix1} becomes small as $A \to \infty$. While we have not sought in this paper to optimize $c_s(A)$ for any value of $s$, the authors suspect that the optimal constant does in fact shrink as $A$ grows, as a consequence of the shrinking ``effective neutral region'' near to the point $p$. 
\end{remark}



\subsection*{Discussion}

\paragraph{$H^{-1}$ decay}

Negative Sobolev norms are {standard quantitative measures} of mixing
for passive scalars.  Under a uniform-in-time bound on the viscous dissipation
of the advecting field, exponential decay is the fastest possible decay of the
$H^{-1}$ norm. This optimal scale is now known to be realized for incompressible Lagrangian flows governed by a wide class of evolution equations with random driving, e.g., stochastic Navier-Stokes \cite{BBPS, bedrossian2022almost, CoopermanRowan} or alternating sine-shear flows \cite{BCZG, Co}.  

A common mechanism in these works is to combine Lagrangian stretching with
quantitative ergodicity of the associated two-point process \cite{dolgopyat2004sample, baxendale1988large}. Positivity of
the top Lyapunov exponent implies repulsion from the diagonal for two nearby
particles; together with suitable irreducibility and recurrence estimates,
this yields a spectral-gap or Harris-type estimate for the two-point motion, hence decay of scalar correlations (c.f. Section 7 of \cite{bedrossian2022almost}; see also \cite{dewitt2026equivalence}).  Positivity also directly forces
small-scale formation: under the mild hypotheses of
\cite[Proposition~2.8 and Theorem~1.14]{BBPS}, for every
$\eta\in(0,\lambda_1)$ and suitable nonzero initial data, there is an almost
surely positive random constant $\delta$ such that
\begin{align}
        \|\nabla g_t\|_{L^p}
        \geq \delta e^{(\lambda_1-\eta)t},
        \qquad t\geq0.
\end{align}
Crucially, however, a positive---or even very large---Lyapunov exponent alone
does not provide the global two-point estimates needed for $H^{-1}$ decay.
The present paper makes this point explicit: neutral fixed points can
trap scalar structure at large scales and enforce only polynomial $H^{-1}$
decay even while the Lyapunov exponent becomes arbitrarily large.

\paragraph{Connections to other works}

At a technical level, our lower bounds on Lyapunov exponents build primarily
on the methods of \cite{BXY,blumenthal2022lyapunov}. The possibility of
almost-sure fixed points, which is excluded in the models treated in
\cite{BXY}, introduces several additional complications: for instance, the argument in \cite{BXY} for ergodicity of Lebesgue measure no longer
applies and must be replaced. The replacement argument we present at the end of Section \ref{sec:prelim} appears new, and yields a 
convenient criterion for verifying ergodicity in random dynamical systems that (1) are known to preserve a locally positive measure and (2) have transition kernels which are not mutually singular w.r.t. Lebesgue measure.  

Our model is a variant of the Pierrehumbert alternating sine-shear model
\cite{P}. Under stronger nondegeneracy assumptions on the shear profiles---in
particular, assumptions excluding almost-sure fixed points---positivity of the
Lyapunov exponent, growth of the $H^1$ norm, and decay of the $H^{-1}$ norm
were established in \cite{BCZG}. See also \cite{Co} for a model admitting
almost-sure hyperbolic, or saddle-type, fixed points. These results are
qualitative and, unlike the present work, do not provide a quantitative lower
bound on the Lyapunov exponent. Related $H^{-1}$ decay estimates for a purely
deterministic ``wedge-shear'' model appear in \cite{elgindi2025optimal}. We also note the recent OpenAI announcement of a positive Lyapunov exponent {on a set of positive Lebesgue measure} for the Chirikov standard map \cite{openai2026mathematics}, a version of which is used in the arguments in Sections \ref{sec:prelim} and \ref{sec:projective}; it is likely the argument in \cite{openai2026mathematics} could be applied to the orientation-reversing standard maps considered in this paper. 

The system may also be viewed as a \emph{randomly switched ordinary
differential equation}. Almost-sure fixed points arise naturally in many such
systems, including the fluid-mechanical models studied in
\cite{AMM,AMM2,AGM,HM}; see also \cite{BH,BBMZ}. 
Finite compositions of alternating shear flows of the type considered
here are dense in suitable classes of symplectomorphisms; see
\cite{berger2025generators}. 

The connection between neutral fixed points and slow---typically
polynomial---rates of mixing is well established in the theory of
intermittent dynamical systems; see, for example,
\cite{PomeauManneville1980,Young1999,LiveraniSaussolVaienti1999,
Hu2004,Gouezel2004}.

\paragraph{Outlook. } 
    It is natural to ask how neutral behavior affects the mixing
       properties of Lagrangian flows more generally.  For instance, in a fluid
       domain with boundary, the no-slip condition gives rise to a submanifold of
       neutral fixed points along which mixing may stagnate.  Can one nevertheless
       prove upper bounds on the mixing rate, even if these bounds are only
       polynomial in time?  Existing approaches based on the two-point process do
       not readily accommodate such neutral sets, and answering this question
       appears to require new ideas.

\subsubsection*{Plan for the paper}

Section \ref{sec:prelim} sets out basic facts regarding random {dynamical} systems and the specific setting of our paper, and wraps up with a proof of Theorem \ref{thm:main}(a). The projective estimates and ultimate lower bounds on Lyapunov exponents in Theorem \ref{thm:main}(b) are given in Section \ref{sec:projective}. We close with a brief treatment of mixing lower bounds as in Theorem \ref{thm:slowMix1} in Section \ref{sec:mixing}.

\section{Preliminaries} \label{sec:prelim} 

    The plan for Section \ref{sec:prelim} is as follows. We start with background on Markov chains and random dynamics in Sections \ref{subsec:backgroundMarkov} and \ref{subsec:backgroundRDS} below. Section \ref{subsec:shearFlows2} applies this framework to alternating shear flows and sets up our scheme of realizing these flows by compositions of `standard-like' maps, along the way establishing existence and almost-sure constancy of Lyapunov exponents as in Theorem \ref{thm:main}(a). 

\subsection{Background on Markov chains}\label{subsec:backgroundMarkov}

Throughout Section \ref{subsec:backgroundMarkov}, we fix a Polish space $Z$ (separable and completely metrizable) and an assignment to each $z \in Z$ of a Borel probability $P(z, \cdot)$ on $Z${, subject} to the natural assumption that for Borel $K \subset Z$, the mapping $z \mapsto P(z, K)$ is Borel measurable. 

For $\varphi : Z \to \R$ bounded {measurable}, we define the corresponding \emph{Markov semigroup} \[P \varphi(z) := \int P(z, dy) \varphi(y) \,. \]
We will assume throughout that $P(z, \cdot)$ is \emph{Feller}, i.e., if $\varphi : Z \to \R$ is bounded and continuous, then $z \mapsto P \varphi(z)$ is likewise continuous. Throughout, $(z_n)$ is a Markov chain on $Z$ with transition kernel $P$, i.e., 
\[\P(z_n \in K | z_{n-1} = z) = P(z, K) \]
for Borel $K \subset Z$. 




\begin{definition}\label{def:stationaryErgodic}\
    \begin{itemize}
        \item[(a)] A Borel probability $m$ on $Z$ {is} called \emph{stationary} if \[m(K) = \int P(z, K) d m(z)\] for all Borel $K \subset Z$. 
        \item[(b)] Let $m$ be a stationary measure. We say that a { bounded measurable} function $\varphi : Z \to \R$ is $m$-\emph{invariant} if 
        \[P \varphi = \varphi \quad m-\text{a.e.}\]
        We say that a set $K$ is $m$-invariant if its indicator function ${\bf 1}_K$ is $m$-invariant.
        \item[(c)] We say that a stationary measure $m$ is \emph{ergodic} if 
        any $m$-invariant function $\varphi$ is $m$-almost surely constant. 
    \end{itemize}
\end{definition}

It is a standard fact (cf. \cite[Chapter I.2]{kifer2012ergodic}) that $m$ is ergodic iff the only $m$-invariant sets have $m$-measure zero or one. 

\subsubsection*{Sufficient condition for ergodicity}

Below, we give a sufficient condition for ergodicity of a stationary measure $m$ appropriate in our setting.


\begin{proposition}\label{prop:suffCondErgodicity}
    Assume $Z$ is a Polish, connected, locally compact topological space, $P$ is a Feller transition kernel, and let $m$ be stationary and locally positive\footnote{That is, for any nonempty $U \subset Z$ open it holds that $m(U) > 0$.}. 
    
    Assume the following property holds: for any $z_0 \in Z$ there is an open set $V_0 \ni z_0$, a time $n_0 \geq 1$ and a mapping
    \[z \mapsto \nu_z(\cdot)\]
    assigning to each $z \in V_0$ a measure $\nu_z$ on $Z$ such that 
    \begin{itemize}
        \item[(i)] $z \mapsto \nu_z$ is TV-continuous\footnote{Given Borel measures $\nu_1, \nu_2$ on $Z$, not necessarily probabilities, the \emph{total variation} distance $d_{TV}(\nu_1, \nu_2)$ is defined as $\sup_{K \in \operatorname{Bor}(Z)} | \nu_1(K) - \nu_2(K)|$. 
        }; 
        \item[(ii)] $P^{n_0}(z, K) \geq \nu_z(K)$ for all Borel $K \subset Z, z \in V_0$; and 
        \item[(iii)] $\nu_{z_0}(Z) > 0$. 
    \end{itemize}
    Then, $m$ is ergodic. 

\end{proposition}



\begin{remark}
{This criterion is, in some sense, a generalization of arguments in \cite{BXY,blumenthal2022lyapunov}. For systems as we have here, for which existence of a locally positive stationary measure is automatic from the problem setting, this method is particularly convenient, as it avoids checking topological irreducibility, c.f. \cite{AMM}, \cite{BCZG}. 
Domination by a TV continuous piece is reminiscent of $T$-chain property, c.f. \cite{meyn2012markov}. This criterion is unrelated to recent approaches to ergodicity of volume-preserving iterated function systems satisfying a uniform expansion property, c.f. \cite{dewitt2026ergodicity, dewitt2024expanding, chung2020stationary, brown2017measure}. 

} 

\end{remark}


The proof to come uses the following definition. 

\begin{definition}\label{def:essentialClosure}
    Given $K \subset Z$ Borel, we define the \emph{essential closure} of $K$, written $\operatorname{EssCl}(K)$, to be the set of $z \in Z$ such that $m(U \cap K) > 0$ for all open $U \ni z$. 
\end{definition}

The following is standard. 
\begin{lemma}\label{lem:propertiesEssCl} Below, assume $Z$ is a Polish space. 
    \begin{itemize}
        \item[(a)] Let $\tilde{\nu}_K \ll m$ be the Borel measure on $Z$ defined so that $\frac{d \tilde{\nu}_K}{dm} = {\bf 1}_K$, the indicator function of $K$. Then, $\operatorname{Supp}(\tilde{\nu}_K) = \operatorname{EssCl}(K)$. 
        \item[(b)] For any Borel $K \subset Z$, it holds that $\operatorname{EssCl}(K)$ is a closed subset of $Z$. 
        \item[(c)] If $m(K) > 0$, then $\operatorname{EssCl}(K) \neq \emptyset$.  
        \item[(d)] Assume $m$ is locally positive and let $K \subset Z$ be any Borel set. Then, 
        \[\operatorname{EssCl}(K) \cup \operatorname{EssCl}(K^c) = Z \,. \] 
    \end{itemize}
\end{lemma}
\begin{proof}[Proof sketch of Lemma \ref{lem:propertiesEssCl}]
    Items (a), (b) are straightforward exercises in measure theory. 
    Item (c) is a consequence of (a) and the fact that a Borel probability on a Polish space is automatically Radon, hence has nontrivial topological support. For (d), assume $z \notin \operatorname{EssCl}(K) \cup \operatorname{EssCl}(K^c)$. By the definition there exists an open $U \ni z$ with $m(U \cap K) = m(U \cap K^c) = 0$. This implies $m(U) = 0$, contradicting local positivity of $m$.   
\end{proof}

\begin{proof}[Proof of Proposition \ref{prop:suffCondErgodicity}]

Fix an $m$-invariant set $K \subset Z$. For the sake of contradiction, assume $m(K) \in (0,1)$. From Lemma \ref{lem:propertiesEssCl}(d), $Z  = \operatorname{EssCl}(K) \cup \operatorname{EssCl}(K^c)$ is a union of closed sets (Lemma \ref{lem:propertiesEssCl}(b)), neither of which are empty (Lemma \ref{lem:propertiesEssCl}(c)). It follows from connectedness of $Z$ that $\operatorname{EssCl}(K) \cap \operatorname{EssCl}(K^c) \neq \emptyset$. Fix $z_0 \in \operatorname{EssCl}(K) \cap \operatorname{EssCl}(K^c)$. Let $n_0, V_0, (\nu_z)_{z \in V_0}$ be as in the hypotheses of Proposition \ref{prop:suffCondErgodicity} applied to $z_0$. 

Let $\mathcal{G}_K$ be the full-$m$ measure set of $z \in Z$ along which $P^{n_0} {\bf 1}_K = {\bf 1}_K$, and observe that 
\begin{align}\label{eq:invA}
    \begin{aligned}
        P^{n_0}(z, K) & = 1 \quad \text{ if } \quad z \in \mathcal{G}_K \cap K \, , \\ 
        P^{n_0}(z, K^c) & = 1 \quad \text{ if } \quad z \in \mathcal{G}_K \cap K^c \, .
    \end{aligned}
\end{align}

Next, note that for any open $U \ni z_0$, $z_0 \in \operatorname{EssCl}(K)$ and $m(\mathcal{G}_K)=1$ imply
\[m(U \cap K) = m(U \cap K \cap \mathcal{G}_K) > 0 \, . \]
In particular, $z_0$ is the limit of a sequence $(z_n) \subset K \cap \mathcal{G}_K$; replacing $K$ with $K^c$ in the above argument gives another sequence $(z_n') \subset K^c \cap \mathcal{G}_K$ converging to $z_0$. 


To complete the proof, note that by \eqref{eq:invA} and the bound $P^{n_0}(z, \cdot) \geq \nu_z(\cdot)$, we have $\nu_{z_n}(K^c) = 0$ and $\nu_{z_n}(K) = \nu_{z_n}(Z)$ for all $n$ sufficiently large. By TV-continuity of $z \mapsto \nu_z$, it follows that 
$\nu_{z_0}(K) = \nu_{z_0}(Z) > 0$. On the other hand, applying the same argument to the sequence $(z_n') \subset K^c \cap \mathcal{G}_K$ gives $\nu_{z_0}(K^c) = \nu_{z_0}(Z)$, a contradiction.

\end{proof}

\subsection{Background on random dynamical systems}\label{subsec:backgroundRDS}



%

We study Markov chains generated by random dynamical systems on an open subset $\Oc$ of a smooth Riemannian manifold $M$. Let $(\Omega_0, \Fc_0, \P_0)$ be a probability space, and suppose that each $\omega \in \Omega_0$ determines a $C^2$ map $F_\omega : M \to M$ such that
\[
F_\omega^{-1}(\Oc) = \Oc
\]
with probability one. For every Borel set $K \subset \Oc$, assume that the function
\[
z \mapsto P(z,K) := \P_0(F_\omega z \in K)
\]
is Borel measurable. The continuity of the maps $F_\omega$ implies that $P$ is a Feller transition kernel on $\Oc$.

Let
\[
(\Omega,\Fc,\P) = \prod_{n=1}^\infty (\Omega_0,\Fc_0,\P_0),
\]
and write $\uo=(\omega_1,\omega_2,\ldots)$ for an element of $\Omega$. For $n \geq 1$, define the random composition
\[
F^n_\uo = F_{\omega_{n}} \circ \cdots \circ F_{\omega_1}.
\]
Given $z_0 \in \Oc$, these compositions generate the Markov chain
\[
z_n = F^n_\uo(z_0) = F_{\omega_{n}}(z_{n-1}), \qquad n \geq 1,
\]
on $\Oc$ with transition kernel $P$.



\subsubsection*{Lyapunov exponents}




We write $T M = \cup_z T_z M$ for tangent bundle of $M$, and write $T \Oc = \cup_{z \in \Oc} T_z M$ for the tangent bundle over $\Oc$. 

In this manuscript, we are interested in Lyapunov exponents, which are limits of the form 
\[\lambda(\uo, z; v) = \lim_{n \to \infty} \frac1n \log | D_zF^n_\uo(v) |\]
for $(\uo, z) \in \Omega \times \Oc$ and $v \in T_z M$. The existence of Lyapunov exponents is the subject of the Multiplicative Ergodic Theorem (MET), summarized below for RDS in this setting relative to an ergodic stationary measure $m$ for $(z_n)$. 

Below, for simplicity we state the MET in the case $M$ is a surface and the $(F_\omega)$ are volume-preserving. We abuse notation somewhat and write $\| D_z F^n_\uo\|$ for the operator norm of $D_z F^n_\uo : T_z M \to T_{F^n_\uo z} M$.

\begin{theorem}[MET, volume-preserving case, $\dim M = 2$]\label{thm:multiplicativeErgodic}
    Let $m$ be an ergodic stationary measure for the Markov chain $(z_n)$ on $\mathcal{O}$. 
    Assume {$\lvert\det D_zF_\omega\rvert=1$ with respect to Riemannian volume and}
    \[\iint \log^+ |D_z F_\omega| d \P_0(\omega) dm(z) < \infty \, . \] Then, one of the following holds. 
    \begin{itemize}
        \item[(a)]$\lim_{n \to \infty} \frac1n \log \| D_z F^n_\uo\| = 0$ 
    holds for $\P \times m$-a.e. $(\uo, z)$; or
        \item[(b)] there exists $\lambda_1 = \lambda_1(m) > 0$ and at $\P \times m$-a.e. $(\uo, z) \in \Omega \times \mathcal{O}$ a line $V_2(\uo, z) \subset T_z M$ such that 
        \begin{itemize}
            \item[(i)] for all $v \in T_z M \setminus V_2(\uo, z)$, \[\lim_{n \to \infty} \frac1n \log \| D_z F^n_\uo v\| = \lambda_1 \, ; \]
            and
            \item[(ii)] \[\lim_{n \to \infty} \frac1n \log \| D_z F^n_\uo |_{V_2(\uo, z)} \| = - \lambda_1 \,. \]
        \end{itemize}
    \end{itemize}

\end{theorem}
In case (a), we write $\lambda_1(m) = 0$. In either case, we will refer to $\lambda_1(m)$ as the \emph{(top) Lyapunov exponent} of $m$. 
The following is standard. 

\begin{corollary}\label{cor:topLEFormula}
    Let $m$ be an ergodic stationary measure for $(z_n)$. For $\P \times m$-a.e. $(\uo, z) \in \Omega \times \Oc$, we have
    \[\lambda_1(m) = \lim_{n \to \infty} \frac1n \log \|D_z F^n_\uo \| \,. \]
\end{corollary}

\subsubsection*{Projective Markov chain}

We assume in the discussion that follows that $F_\omega : \Oc \to \Oc$ is a local diffeomorphism for all $\omega \in \Omega_0$, which in particular implies $D_z F_\omega : T_z M \to T_{F_\omega z} M$ is invertible for all $z \in \Oc$.  
Our aim here is to define a Markov chain tracking the evolution of tangent directions under iterates of the derivative $D_z F^n_\uo = D_{F^{n-1}_\uo(z)} F_{\omega_n} \circ \dots \circ D_z F_{\omega_1}$. 

To this end, write $P M = \cup_{z \in M} P_z M$ for \emph{projective bundle} with fibers $P_z M$ the projectivization of each $T_z M$. We write $P \Oc = \cup_{z \in \Oc} P_z M$ for restriction of $PM$ to $\Oc \subset M$. For nonzero $v \in T_z \Oc $, we write $[v] \in P_z \Oc$ for the corresponding projective line in $T_z M$. Conversely, given $[v] \in P_z \Oc$, will always assume representative $v \in T_z \Oc$ is a unit vector. 

With this notation, we define the \emph{projective dynamic} $\hat F_\omega : P \Oc \circlearrowleft$ associated to $F_\omega$, given by 
    \[\hat F_\omega(z, [v]) = (F_\omega(z) , [D_z F_\omega(v)]) \,. \]
Parallel to the above, the projective dynamics gives rise to the \emph{projective Markov chain} $(z_n, [v_n])$, defined through 
    \[(z_n, [v_n]) = \hat F^n_\uo(z_0, {[v_0]}) = (F^n_\uo(z_0), [D_{z_0} F^n_\uo (v_0)]) \]
for $(z_0, {[v_0]})$ fixed. 
Let $\hat P$ denote the corresponding Markov transition kernel. 

Stationary measures $\hat m$ for $(z_n, {[v_n]})$ are defined as previously. In relation to the Markov chain $(z_n)$ on $\Oc$, we note that:  
\begin{itemize}
    \item[(i)] any stationary measure $\hat m$ for $(z_n, {[v_n]})$ projects to a stationary measure $m$ for $(z_n)$ via 
    \[\hat m\{ (z, {[v]}) : z \in K\} = m(K)\]
    for Borel $K \subset \Oc$; and 
    \item[(ii)] given a stationary $m$ for $(z_n)$, there always exists $\hat m$ stationary for $(z_n, {[v_n]})$ projecting to $m$ in the sense of (i). 
\end{itemize}

Ultimately, stationary measures for $(z_n, {[v_n]})$ will be used to obtain lower bounds on $\lambda_1$ as follows: 
\begin{lemma}[Lemma 6, \cite{BXY}] 
    \label{lem:lowerBoundLE2}
    Let $m$ be an ergodic stationary measure for $(z_n)$, and assume
    \[
        \int_{\Omega_0}\int_{\Oc}\log^+|D_zF_\omega|\,
        dm(z)\,d\P_0(\omega)<\infty.
    \]
    Let $\hat m$ be stationary for $(z_n,{[v_n]})$ and project to $m$. Then
    \begin{align}\label{eq:lowerBoundLEProj2}
        \lambda_1(m)
        \geq
        \int_{\Omega_0}\int_{P\Oc}
        \log|D_zF_\omega(v)|\,d\hat m(z,[v])\,d\P_0(\omega),
    \end{align}
    where $v$ denotes either unit representative of $[v]$. 
\end{lemma}

\subsection{Alternating shear flows}\label{subsec:shearFlows2}

We now turn to the main setting of the paper and models under consideration, addressing the Markov chain framework and ergodicity. We close Section \ref{subsec:shearFlows2} with the proof of Theorem \ref{thm:main}(a) on existence and constancy of Lyapunov exponents. 

\subsection*{Setup}

{

    
    We specialize now to $M = \T^2$, the flat torus. 
    Recalling the collection of shear profiles $\mathcal{H} = \{ h_1, \dots, h_k\}$ as in Assumption \ref{ass:maps}, we write 
    \[\mathcal{Z} = \{ x \in [0,1) : h_i(x) = 0 \text{ for all } 1 \leq i \leq k \}\]
    for the set of common zeros of $\{ h_i\}$, and 
    \[\Oc = \T^2 \setminus (\mathcal{Z} \times \mathcal{Z})  \]
    for the state space of our random shear system. 
    Throughout we identify $P \Oc = \Oc \times P^1$, using that $M = \T^2$ is {globally} parallelizable. Here, $P^1$ is the usual projective line. 

For the space of possible noise samples, we define
\[\Omega_0 = \{ 1, \dots, k\} \times [A - \e, A + \e]  \, , \]
with probability measure $\P_0$ the product of uniform {probability} measures on each of these sets{. Let} $\Omega, \P$ be the space of {sequences} $\uo = (\omega_1, \omega_2, \dots)$ with $\omega_i \in \Omega_0, \omega_i = (J_i, a_i)$ as in Assumption \ref{ass:noise}.

\subsubsection*{Realization by `standard-like' maps}

With notation as in Section \ref{sec:intro} and Assumption \ref{ass:noise}, we now turn to setting down the realization of the time-$n$ maps $\varphi^n$ as compositions of `standard-like' maps. 

}


At integer times \(n\geq1\),
\begin{equation}\label{eq:compositionFormofLagrangian1}
    \varphi_\omega^n
    =H_{n}\circ V_{n}\circ\cdots\circ H_1\circ V_1,
\end{equation}
where for $i \geq 1$,
\[
    V_i=V_{a_{2i-1}f_{2i-1}},
    \qquad
    H_i=H_{a_{2i}f_{2i}},
\]
and, for \(f:\T\to\R\),
\[
    V_f(x,y)=(x,y+f(x)),
    \qquad
    H_f(x,y)=(x+f(y),y).
\]

For $f : \T \to \R$, define the standard-like map
\[
    \bF_f(q,p)=(f(q)+p,q) \,.
\]
The following is immediate.   
  \begin{lemma}[Realization by standard-like maps]\label{lem:realizeStdMaps}
    For \(f,g:\T\to\R\),
    \[
        \bF_f\circ\bF_g=H_f\circ V_g.
    \]
    Consequently, it holds that for $\uo \in \Omega, n \geq 0$, 
\[\varphi^n = F_{\omega_{2n}} \circ \dots \circ F_{\omega_1} = F^{2n}_\uo \]
where for $\omega = (J, a) \in \Omega_0$, we define
\[F_\omega = \bF_{a h_J} \, . \]
\end{lemma}



Finally, as above, we write $(z_n)$ and $(z_n, [v_n])$ for the associated Markov chains on $\Oc$ and $P \Oc$. 
For $f : \T \to \R$ let $\hat{\bF}_f$ denote the associated projective action on the projective bundle $P \T^2$.

\begin{remark}
    We refer to maps {of} the form $\bF_f$ as ``standard-like'', since $\bF_f$ strongly  resembles (a coordinate-change of) the famous Chirikov standard map
    \[(q, p) \mapsto \begin{pmatrix}
        f(q) - p \\ q
    \end{pmatrix}\]
    with $f(q) := 2 q + K \sin (2 \pi q)$, where $K \geq 0$ is a fixed parameter. 

    We note that the usual standard map is orientation-preserving, while our maps $\bF_f$ are orientation-reversing ($\det D \bF_f \equiv -1$). This is consistent with $\det D\varphi^n \equiv 1$, however, since only an even number of standard-like maps $\bF_f$ appear in the compositions forming $\varphi^n$. 
\end{remark}

\subsubsection*{Ergodicity}

\begin{proposition}\label{prop:ergodicity} 
    Under Assumptions \ref{ass:noise}, \ref{ass:maps}, the following holds. 
    Let $(F^n_\uo)$ be the random composition of standard-like maps as above. Then, 
    \begin{itemize}
        \item[(a)] The open set $\Oc \subset \T^2$ is invariant under every $F_\omega, \omega \in \Omega_0$. 
        \item[(b)] Normalized Lebesgue measure $m$ on $\Oc$ is stationary and ergodic for the Markov chain $(z_n)$ induced by $(F^n_\uo)$. 
    \end{itemize}
    
    
\end{proposition}

\begin{proof} Invariance of $\mathcal{O}$ and stationarity of Lebesgue measure $m$ are evident. It remains to check ergodicity; we do this by confirming the hypotheses of Proposition \ref{prop:suffCondErgodicity}, i.e., existence at each $z_0 = (q_0, p_0) \in \Oc$ of a time $n_0$ and a nontrivial $TV$-continuous family $z \mapsto \nu_z$ subordinate to the transition kernels $P^{n_0}$. In the coming argument we will assume $\mathcal{H}$ consists of a single shear profile $h$; the case of multiple shear profiles is handled similarly, and is omitted for brevity. 

With $(q_0, p_0) \in \Oc$ and shear amplitudes $(a_1, a_2, \dots)$ fixed, let us write $q_1, q_2, \dots$ for
\[q_{i +1} = a_{i + 1} h(q_i) + q_{i-1} \, , \]
with $q_{-1} := p_0$. Note $p_i = q_{i -1}$ for all $i$. 

\paragraph{Case 1: $q_0 \notin \mathcal{Z}$.} In this case, we will set $n_0 = 2$. Define $H^{(2)}_{(q,p)} $ via
\[H^{(2)}_{(q,p)}(a_1, a_2) = \bF_{a_2 h} \circ \bF_{a_1 h}(q,p) \, .\]
Observe that 
\[D H^{(2)}_{(q_0, p_0)}(a_1, a_2) = \begin{pmatrix}
    \ast & h(q_1) \\ h(q_0) & 0 
\end{pmatrix} \, , \qquad \det DH^{(2)}_{(q_0, p_0)}(a_1, a_2) = - h(q_0) h(q_1) \, .\]
Above, $\ast$ stands for a term we will not use. 

Fix $a_1^*$ such that $a_1^* h(q_0) + p_0 \notin \mathcal{Z}$. Let $a_2^*$ be arbitrary and fix a relatively open neighborhood $(a_1^*, a_2^*) \in J^* \subset [A - \epsilon, A + \epsilon]^2$. If $J^*$ is sufficiently small, then $\det DH^{(2)}_{(q_0, p_0)} \neq 0$ for $(a_1, a_2) \in J^*$, hence $H^{(2)}_{(q_0, p_0)}|_{J^*}$ is a diffeomorphism onto its image. 
As this is an open condition, there exists a {small} neighborhood $V_0$ of $(q_0, p_0)$ such that $H^{(2)}_{(q,p)}|_{J^*}$ is a diffeomorphism onto its image for all $(q,p) \in V_0$. 

In the single-profile case, we identify $\P_0$ with the uniform probability measure on $[A-\epsilon,A+\epsilon]$, and write $\P_0^n=\P_0^{\otimes n}$ for its $n$-fold product.

For $(q,p) \in V_0$, define
\[\nu_{(q,p)} = (H^{(2)}_{(q,p)})_* \left(\P_0^2|_{J^*}\right) \, . \]
Then, $(q,p) \mapsto \nu_{(q,p)}$ is TV-continuous, and 
\[P^2((q,p), \cdot) \geq \nu_{(q,p)}\]
holds for all $(q,p) \in V_0$, while $|\nu_{(q_0, p_0)}| = \P_0^2(J^*) > 0$ by construction. 

\paragraph{Case 2: $q_0 \in \mathcal{Z}$.} In this case, we will set $n_0 = 3$. Define $H^{(3)}_{(q,p)}$ via 
\[H^{(3)}_{(q,p)}(a_1, a_2,a_3) = \bF_{a_3 h} \circ \bF_{a_2 h} \circ \bF_{a_1 h}(q,p) \, .\]
Writing $D_{(a_2, a_3)}$ for the derivative w.r.t. $a_2, a_3$ with $a_1$ fixed, it holds that 
\[D_{(a_2, a_3)} H^{(3)}_{(q_0,p_0)}(a_1, a_2, a_3)  = \begin{pmatrix}
    \ast & h(q_2) \\ h(q_1) & 0 
\end{pmatrix} \, , \qquad \det D_{(a_2, a_3)} H^{(3)}_{(q_0, p_0)}(a_1, a_2, a_3) = - h(q_1) h(q_2) \, .\]

Fix $a_1^*, a_3^*$ arbitrary and fix $a_2^*$ such that $a_2^* h(p_0) + q_0 \notin \mathcal{Z}$. Note that this is possible since $p_0 \notin \mathcal{Z}$ automatically when $q_0 \in \mathcal{Z}$. It follows that $H^{(3)}_{(q_0, p_0)}$ is a submersion at $(a_1^*, a_2^*, a_3^*)$, hence $H^{(3)}_{(q_0, p_0)}$ has constant full rank along $J^*$, where $J^*$ is a sufficiently small, relatively open set containing $(a_1^*, a_2^*, a_3^*)$. The conclusions in Case 1 now apply with 
\[\nu_{(q,p)} := (H^{(3)}_{(q,p)})_* \left(\P_0^3|_{J^*}\right) \]
for $(q,p)$ in a sufficiently small neighborhood $V_0$ of $(q_0, p_0)$. 
\end{proof}

\subsection*{Proof of Theorem \ref{thm:main}(a)}

\begin{proof}
Let $m$ denote normalized Lebesgue measure on $\Oc$. By Proposition
\ref{prop:ergodicity}, $m$ is stationary and ergodic for the Markov chain
generated by the standard-like maps $F_\omega$. Moreover,
\[
    D_{(q,p)}F_\omega
    = \begin{pmatrix} a h_J'(q) & 1 \\ 1 & 0 \end{pmatrix},
    \qquad \omega=(J,a).
\]
Since the family $\Hc$ is finite and $a\in[A-\e,A+\e]$, the norm of this
matrix is bounded uniformly in $\omega$ and $(q,p)$. In particular, the
integrability hypothesis in Theorem \ref{thm:multiplicativeErgodic} holds.
That theorem and Corollary \ref{cor:topLEFormula} therefore give a
deterministic constant $\lambda_1^F$ such that
\[
    \lim_{N\to\infty}\frac{1}{N}\log\|D_zF_\uo^N\|
    =\lambda_1^F
\]
for $\P\times m$-almost every $(\uo,z)\in\Omega\times\Oc$.

By Lemma \ref{lem:realizeStdMaps}, $\varphi_\uo^n=F_\uo^{2n}$ at every
integer time $n$. Taking the subsequence $N=2n$ in the preceding limit gives
\begin{equation}\label{eq:integerTimeLE2}
    \lim_{n\to\infty}\frac{1}{n}\log\|D_z\varphi_\uo^n\|
    =2\lambda_1^F.
\end{equation}
It remains only to pass from integer to continuous time, which follows on noting that for $n \geq 1, s \in [0,1]$, the portion of flow
\[\varphi_\uo^{n+s}\circ(\varphi_\uo^n)^{-1}
\]
occurring between times $n$ and $n+s$, and its inverse, have bounded $C^1$ norm uniformly in $n, s$. \qedhere


\end{proof}

\section{Projective estimates} \label{sec:projective} 

Purpose of this section is to complete the proof of Theorem \ref{thm:main}(b). 
The proof we present follows the approach of \cite[Theorem 1]{BXY} for Chirikov standard maps. 
We begin by summarizing elements of the proof of \cite[Theorem 1]{BXY} that carry over essentially unchanged (Section \ref{subsec:recallBXY}). Elements of the proof that do change will be documented in Section \ref{subsec:whatsNew}. 



As it makes little difference for our analysis, we assume throughout Section \ref{sec:projective} that $\mathcal{H} = \{ h \}$ where $h$ is a fixed, nonconstant trigonometric polynomial of degree $\leq D$. The multi-profile case is justified at the end of Section \ref{subsec:whatsNew} (Remark \ref{rmk:multiProfile3}). 
Throughout, $A > 2$ is sufficiently large and $\epsilon \leq 1$.


\subsection{Proof of Theorem \ref{thm:main}(b)}\label{subsec:recallBXY}



\paragraph{Notation.} 
For $\theta \in (-\pi/2, \pi/2]$ set
\[u_\theta = \begin{pmatrix}
  \cos \theta \\ \sin \theta
\end{pmatrix} \, .\]
With $({z_n}, [v_n])$ the projective Markov chain as in Section \ref{subsec:backgroundRDS}, 
 define the process $(\theta_n)$ so that 
\[[v_n] = [u_{\theta_n}] \,. 
\]


\begin{proposition}\label{prop:primaryStatMassEst3}
  Let $\hat m$ be any projective stationary measure on $P \Oc$ projecting {to} Lebesgue measure $m$. Let $A$ be sufficiently large and let $N \geq 1$ and $\uo \in \Omega$ be arbitrary. Then, there exists a set $G_N = G_N(\uo) \subset \Oc$ with 
  \begin{align}
    m(G_N^c)
    \leq C N A^{-1/(4D)},
  \end{align}
  such that 
  \begin{align}
    \hat m\left\{
      (q_0,p_0,\theta_0)\in P\Oc:
      (q_0,p_0)\in G_N,\;
      |\tan\theta_N|>1
    \right\}
    \leq
    C\left(
      A^{-1/(10D)}
      +\epsilon^{-3}A^{-N/2}
    \right) \,. 
  \end{align}
\end{proposition}

Equipped with Proposition \ref{prop:primaryStatMassEst3}, we summarize below how to complete proof of Theorem \ref{thm:main}(b).

\begin{proof}[Proof of Theorem \ref{thm:main}(b)]
Let $\eta \in (0,1)$; we seek to show
\[\lambda_1^F \geq (1 - \eta) \log A\]
for appropriate $\epsilon$ and for $A$ sufficiently large. 

Let $N \geq 1$, to be specified shortly. Lemma \ref{lem:lowerBoundLE2} and the stationarity of
  $\hat m$ imply
  \[
    \lambda_1^F
    \geq
    \int_{\Omega_0^{N+1}}
      I(\omega_1,\ldots,\omega_{N+1})\,
      d\P_0(\omega_1)\cdots d\P_0(\omega_{N+1}).
  \]
where
  \[
    I(\omega_1,\ldots,\omega_{N+1})
    =\int_{P\Oc}
      \log\|D_{z_N}F_{\omega_{N+1}}(u_{\theta_N})\|
      \,d\hat m(z_0,\theta_0).
  \]
We will bound $I(\omega_1, \dots, \omega_{N+1})$ separately for each $(\omega_1, \dots, \omega_{N+1}) \in \Omega^{N+1}_0$. 

With this noise path fixed, let $G_N$ be as in Proposition
  \ref{prop:primaryStatMassEst3} for the prefix
  $(\omega_1,\ldots,\omega_N)$, and define
  \[
    G_N^*
    =G_N\cap\{z_0:|h'(q_N)|\geq\delta_0\}
  \]
  where $\delta_0 > 0$ will be specified shortly. Set
  \[
    \mathcal G
    =(G_N^*\times P^1)\cap\{|\tan\theta_N|\leq1\},
    \qquad
    \mathcal B=P\Oc\setminus\mathcal G \, .
  \]

  Observe that for $(z_0, \theta_0) \in \mathcal{G}$, 
\[
\|D_{z_N} F_{\omega_{N+1}} u_{\theta_N}\|
\geq 
C^{-1} \delta_0 A
\]
assuming $A$ is sufficiently large, depending on $\delta_0$. This provides strong growth along $\mathcal{G}$. 
For the `bad' contribution $\mathcal{B}$, we apply the crude lower bound
\[\|D_{z_N} F_{\omega_{N+1}} u_{\theta_N}\| \geq C^{-1} A^{-1}\]
and the mass estimate
  \begin{align*}
  \hat{m}(\mathcal{B}) &\leq  m((G_N^*)^c)
      +\hat m\{z_0\in G_N,\ |\tan\theta_N|>1\} \\
    & \leq m(G_N^c) +m\{z_0:|h'(q_N)|<{\delta_0}\}
    +\hat m\{z_0\in G_N,\ |\tan\theta_N|>1\} \, .
    \end{align*}
We have addressed the first and third terms; for the second we have the following. 

\begin{claim}\label{cla:sublevelEst3}
  There exists $C > 0$ such that
  \[m\{z_0:|h'(q_N)|<\delta_0\} \leq C \delta_0^{1/(2D)}\]
\end{claim}
\begin{proof}[Proof of Claim]
  By volume preservation, 
  \[m\{z_0:|h'(q_N)|<\delta_0\} = m \{ z_0 : |h'(q_0)| < \delta_0\} = \Leb\{ |h'| < \delta_0\} \, .\]
  Since $h$ is a nonconstant trigonometric polynomial of degree at most $D$, $h'$ is as well. As such, the roots of $h'$ have degree at most $2D$ -- that is, $h'(q) = 0$ implies $h^{(\ell + 1)}(q) \neq 0$ for some $\ell \in 1, 2 \dots, 2D$. The claim now follows from Taylor's theorem. \qedhere


\end{proof}

Plugging in this and the remaining estimates from Proposition \ref{prop:primaryStatMassEst3}, we conclude
  \begin{align*}
    \hat m(\mathcal{B}) \leq C\left( N A^{-1/(4D)} +  \delta_0^{1/(2D)} + 
      A^{-1/(10D)}
      +\epsilon^{-3}A^{-N/2}\right)
     \,. 
  \end{align*}

  At this point, we fix
  \[\delta_0 = A^{-\eta/2} \, , \qquad N = \lceil A^{\frac{1}{4D}-\delta/2}\rceil \, . \]
Taking 
\[\epsilon \geq A^{- \frac16 A^{\frac{1}{4D}-\delta}}\]
gives
\[\epsilon^{-3} A^{-N/2} \leq \epsilon^{-3} A^{-\frac12 A^{\frac{1}{4D} - \delta/2}} \leq A^{\frac12 A^{\frac{1}{4D}-\delta} -\frac12 A^{\frac{1}{4D} -\delta/2}} \leq A^{-1}\]
for $A$ sufficiently large. In all, these choices ensure $\hat m(\mathcal{B}) \leq C A^{-c}$ for some $c > 0$ small, with constants depending on $\eta, \delta$ and $A$ sufficiently large. 

Combining, we obtain the lower bound
\[I(\omega_1, \dots, \omega_{N+1}) \geq \left(1 - \frac{\eta}{2}\right) (1 - \hat m(\mathcal{B})) \log A - C - C A^{-c} \log A \, , \]
which is $\geq (1 - \eta) \log A$ on again taking $A$ sufficiently large. Integrating in $\P_0(\omega_1, \dots, \omega_{N+1})$ completes the proof. \qedhere




  {\color{blue}
}

\end{proof}

\subsubsection*{Proof sketch of Proposition \ref{prop:primaryStatMassEst3}}

The primary ingredient here is the following version of \cite[Lemma 9]{BXY}.

\begin{lemma}[Stationary Mass Estimate]\label{lem:aPrioriStatMass3}
  Let $\hat m$ be any projective stationary measure projecting to Lebesgue measure $m$. Then, for any Borel $K \subset \Oc \times \{ |\tan \theta| > 1\} $ it holds that 
  \[\hat m(K) \leq C \left(A^{- 1/(10D)} + \epsilon^{-3} \Leb_{P \T^2}(K)\right) \,,  \]
  where $C$ depends only on $\mathcal{H}$. 
\end{lemma}

The proof of Lemma \ref{lem:aPrioriStatMass3} is more involved than that for the standard map model in \cite{BXY} due to the noise model used here. The proof of Lemma \ref{lem:aPrioriStatMass3} is given in Section \ref{subsec:whatsNew}. 

\begin{proof}[Proof of {Proposition} \ref{prop:primaryStatMassEst3} assuming Lemma \ref{lem:aPrioriStatMass3}]

{As before, we write $a_i$ for the $i$-th random amplitude} and, for
  $z_0=(q_0,p_0)\in\Oc$, write
  \[
    z_i=F_\uo^i(z_0)=(q_i,p_i).
  \]
  Define
  \[
    G_N
    =\left\{z_0\in\Oc:
      |h'(q_i)|\geq A^{-1/2}
      \text{ for every }0\leq i<N
    \right\}.
  \]
  Since $h'$ is a nonzero trigonometric polynomial of degree at most
  $D$, its zeros have order at most $2D$. Consequently,
  \[
    \Leb_\T\{|h'|<\delta\}\leq C\delta^{1/(2D)}
  \]
  for all sufficiently small $\delta>0$. Each $F_{\omega_i}$ preserves
  Lebesgue measure, so the $q_i$-marginal of
  $(F_\uo^i)_*m=m$ is Lebesgue measure on $\T$. A union bound therefore
  gives
  \begin{align*}
    m(G_N^c)
    &\leq \sum_{i=0}^{N-1}
      m\{|h'(q_i)|<A^{-1/2}\} \leq C N A^{-1/(4D)}.
  \end{align*}

  It remains to estimate the exceptional projective directions over
  $G_N$. Fixing $(q_0, p_0) \in G_N$, it will suffice to provide an upper bound on $\Leb\{ \theta_0 : |\tan \theta_N| > 1\}$ in the fiber over $(q_0, p_0)$. This part is a repetition of \cite[Lemma 9]{BXY}, the main points of which we recall. 
  Below, we write $\vartheta_0^-$ for right singular vector corresponding to bottom singular value $\sigma_2(D_{z_0} F^N_\uo)$, and $\vartheta_N^-$ for left singular vector, noting $D_{z_0} F^N_\uo(u_{\vartheta^-_0})$ is parallel to $u_{\vartheta^-_N}$. 

  Writing $b_i=a_{i+1} h'(q_i)$, the time-$N$ derivative $DF^N_\uo$ at $(q_0, p_0)$ is a product over the matrices
    \[D_{z_i} F_{\omega_{i+1}} = \begin{pmatrix}
      b_i & 1 \\ 1 & 0 
    \end{pmatrix} \, . \]
    Our lower bounds along $G_N$ imply $|b_i| \geq C^{-1} A^{1/2}$ for all $i = 0, 1, \dots, N-1$. In particular, 
    $\{ |\tan \theta| > 1\}$ is backward invariant for each of the composed matrices, and mapped into $\{ |\tan \theta| > 2\}$. 
    From here, the key points are as follows: 
    \begin{itemize}
      \item[(i)] $\sigma_1(D_{z_0} F^N_\uo) \geq (C^{-1} A^{1/2})^N$; and 
      \item[(ii)] 
      {$\vartheta^-_0$ and $\vartheta^-_N$ sit} in $\{ |\tan \theta| > 2\}$, well inside the vertical cone.
    \end{itemize}

It follows that the projective action of $(D_{z_0} F^N_\uo)^{-1}$ maps $\{ |\tan \theta| > 1\}$ into itself, and is uniformly strongly contracting along this cone to order $\leq (C A^{-1})^N \leq A^{-N/2}$ on taking $A$ sufficiently large. The conclusion now follows. 
    From this, the image of $\{ |\tan \theta| > 1\}$ under the time-$N$ inverse is therefore an arc of length $\lesssim A^{-N/2}$. \qedhere

\end{proof}

\subsection{Proof of Lemma \ref{lem:aPrioriStatMass3}}\label{subsec:whatsNew}

As alluded to earlier, we document here ingredients in the proof of Theorem \ref{thm:main} requiring changes to the original method of \cite{BXY}. The computations required are more involved, and some different ideas will be used, e.g., the use of trigonometric polynomials for the shear profiles.


\paragraph{Notation.} Earlier, we parametrized $P^1$ by an angle $\theta$. Below, we use the alternative coordinate
\[k = \tan \theta \in \R \cup \{ \infty\} \, . \]
Throughout, in computations involving these coordinates we follow the conventions
\[\frac{1}{0} = \infty \, , \qquad \frac{1}{\infty} = 0 \, . \]
Let us write $(q_i, p_i, k_i)$ for the projective Markov chain on $P \Oc$ in these coordinates.

{


For $(q_0, p_0,k_0) \in P \Oc$, define $\hat H = \hat H^{(3)}_{(q_0, p_0, k_0)} : [A - \epsilon, A + \epsilon]^3 \to P \Oc$ via
\[\hat H(a_1, a_2, a_3) = \hat{\bF}_{a_3 h} \circ \hat{\bF}_{a_2 h} \circ \hat \bF_{a_1 h} (q_0, p_0, k_0) = (q_3, p_3, k_3) \, . \]
Observe that, for the time-$3$ transition kernel on $P\Oc$, we have 
\[\hat P^3((q_0, p_0, k_0), \cdot) = (\hat H^{(3)}_{(q_0, p_0, k_0)})_* (\P_0^3) \, , \]
where as earlier $\P_0$ is the uniform distribution on $[A - \epsilon, A + \epsilon]$.

Below, we will write \[r(q) := \frac{h'(q)}{h(q)}\] where defined.

The bulk of the work is in showing the following.}

\begin{lemma}\label{lem:jacobian3} \ 
  
  \begin{itemize}
    \item[(a)] For any $(q_0, p_0, k_0)$ in $P \Oc$, we have in $(q, p, k)$ coordinates\footnote{That is, $\det D\hat H$ treats the range of $D\hat H$ as $\R^3$, without the correction to the metric coming from the use of $k$ coordinates on $P^1$. This is taken into account in Corollary \ref{cor:densityPush3}.  }{, where defined,} 
    \[\det D\hat H = M_0 \left(a_2 M_1  + M_2 + M_3 \right)\]
    where 
    \begin{align}
      M_0 & = k_3^2 h(q_0)  h(q_2) \, , \\
      M_1 & = k_2^2 \left(h'(q_1)^2- h(q_1) h''(q_1)\right) \, , \\ 
      M_2 & = k_2^2k_1^2 h(q_1)   r(q_0)  \, , \\
      M_3 & = - h(q_1) r(q_2) \, .
    \end{align}
    \item[(b)] Assume $q_0 \notin \mathcal{Z}$. Then, $\hat H_* (\P_0^3) \ll \Leb$ for such $(q_0, p_0, k_0)$. 
    \item[(c)] There exists $C$, depending only {on} $h$, with the following property. 
    Fix $(q_0, p_0, k_0), (q_3, p_3, k_3) \in P \Oc$ {with $k_3\in\mathbb R$} and assume 
    \begin{itemize}
      \item[(i)] $q_0, p_3 \notin \mathcal{Z}$; and
      \item[(ii)] $p_3 \neq q_0$. 
    \end{itemize}
    Define 
    \[\mathcal{S}_{\rm adm} = \{ (a_1, a_2, a_3) \in [A-\epsilon, A + \epsilon]^3 : q_1, q_2 \notin \mathcal{Z}\} \,. \]

    Then, there are at most $C A$ values $(a_1, a_2, a_3) \in \mathcal{S}_{\rm adm}$ for which 
    \[\hat H_{(q_0, p_0, k_0)}(a_1, a_2, a_3) = (q_3, p_3, k_3) \, .\]
  \end{itemize}
\end{lemma}


The following analogue of \cite[Corollary 8]{BXY} addresses the form of $\hat P^3$. 
\begin{corollary}\label{cor:densityPush3}
  {Assume $q_0\notin\mathcal Z$.} The density of $\hat H_*(\P_0^3)$ on $P \Oc$ with respect to Lebesgue measure $\frac{1}{2\pi} d q_3 dp_3 d\theta_3$ is given by
  \begin{align}
   (q_3, p_3, k_3) \mapsto \frac{2\pi  (1 + k_3^2)}{  (2 \epsilon)^3}
    \sum_{\substack{(a_1, a_2, a_3) \in \mathcal{S}_{\rm adm} \\ \hat H(a_1, a_2, a_3) = (q_3, p_3, k_3)}} \frac{1}{|\det D \hat H(a_1, a_2, a_3)|} \,. 
  \end{align}
\end{corollary}

\begin{proof}[Proof of Lemma \ref{lem:aPrioriStatMass3} assuming Lemma \ref{lem:jacobian3}] 
Throughout, $K \subset \Oc \times \{ |\tan \theta| \geq 1\}$ is a fixed set, and we seek to bound $\hat m(K)$ from above. 

Below, $C \geq 1$ stands for a sufficiently large constant -- possibly different line to line -- which depends only on the shear profile $h$. We recall (Claim \ref{cla:sublevelEst3}) that there exists $C > 0$ such that
\[| \{ |h| \leq \delta\}| \leq C \delta^{1 / 2D} \,. \]
A similar estimate holds for $|\{ |h'| \leq \delta\}|$. 
In what follows, $c > 0$ is fixed, to be specified later on. Given $(a_1, a_2, a_3) \in \Omega_0^3$, we set
\[
\mathcal{B} = \mathcal{B}(a_1, a_2, a_3) = \left(B \cup (\bF_{a_1 h}^{-1} B) \cup ((\bF_{a_2 h}\circ\bF_{a_1 h})^{-1} B)\right) \times P^1 \subset P \Oc 
\]
where $B = \{(q, p) \in \T^2 : |h(q)| \leq A^{-c} \text{ or } |h'(q)| \leq A^{-c} \}$. Note by {volume preservation} that for $(a_1, a_2, a_3)$ fixed, 
\[\hat m(\mathcal{B}) \leq C A^{-c / (2D)} \,. \]

Writing $\hat P^n_{z_0}(\cdot)$ for the time-$n$ transition kernel starting from $(q_0, p_0, k_0)$, stationarity implies 
\begin{align*}
  \hat m(K) & = \int_{P \Oc} \hat P^3_{(q_0, p_0, k_0)}(K) d \hat m(q_0, p_0, k_0) \\ 
  & = \int_{\Omega_0^3 \times P \Oc} {\bf 1}_K(q_3, p_3, k_3) d (\P_0^3 \times \hat m)(a_1, a_2, a_3, q_0, p_0, k_0) 
\end{align*}
where ${\bf 1}_K$ is the indicator function for $K$. 
We split the above into integrals over the ``bad set''
\[\{(a_1, a_2, a_3; q_0, p_0, k_0) : (q_0, p_0, k_0) \in \Bc(a_1, a_2, a_3) \}\]
and its complement, the ``good set''. 

The contribution from the bad set is bounded
\[
\leq \int_{\Omega_0^3} \hat m(\mathcal{B}(a_1, a_2, a_3)) d \P_0^3(a_1, a_2, a_3) \leq C A^{-c / (2D)} \,. 
\]
Applying change-of-variables, the contribution from the good set is
\begin{gather*}\int_{(q_3, p_3, k_3) \in K} \frac{2 \pi(1 + k_3^2)}{(2 \epsilon)^3 } \left[\int \left( \sum_{\substack{(a_1, a_2, a_3) \in \mathcal{S}_{\rm adm} \\ \hat H(a_1, a_2, a_3) = (q_3, p_3, k_3) \\ }} \frac{{\bf 1}_{\Bc(a_1, a_2, a_3)^c}(q_0, p_0, k_0)}{J} \right) d \hat m(q_0, p_0, k_0)\right]  {\frac{dq_3\,dp_3\,d\theta_3}{2\pi}} 
\end{gather*}
with $J = | \det D \hat H|$.

We will bound $J$ from below using our setup and the constraints $(q_0, p_0, k_0) \notin \mathcal{B}(a_1, a_2, a_3), |k_3| \geq 1$. 
To start, we observe that 
\begin{align*}
  |M_0|  \geq k_3^2 A^{-2c} \, , \quad  
  |M_2|  \geq C^{-1} k_2^2 A^{2 - 4 c}
\end{align*}
and
\begin{align*}
  |M_1|  \leq C k_2^2 \, , \quad 
  |M_3|  \leq C A^{c} \,, 
\end{align*}
having used in the bound on $M_2$ that $k_2 = k_3^{-1} - a_3 h'(q_2)$, hence $|k_2| \geq C^{-1} A^{1-c}$. Plugging in, 
\begin{align*}
J &= | M_0 (a_2 M_1 + M_2 + M_3)| \\ 
& \geq C^{-1} A^{-2c} k_3^2 (k_2^2 (A^{2 - 4 c} - A) - C A^c ) \\ 
& \geq C^{-1} A^{2 - 6 c} k_3^2 k_2^2 \\ 
& \geq C^{-1} A^{4 - 8 c} k_3^2 \, ,
\end{align*}
assuming $ c< 1/4$ from the second to third lines.

Collecting, and plugging in the $O(A)$ preimage estimate from Lemma \ref{lem:jacobian3}(c), the contribution from the good set is therefore bounded
\[
\leq C A \cdot A^{-(4 - 8c)} \epsilon^{-3}{\operatorname{Leb}_{P\mathbb T^2}(K)} \leq C \epsilon^{-3}{\operatorname{Leb}_{P\mathbb T^2}(K)}
\]
on setting $c = 1/5$ and using that 
\[\frac{1 + k_3^2}{k_3^2} \leq 2\]
when $|k_3| \geq 1$. This completes the proof of Lemma \ref{lem:aPrioriStatMass3}. \qedhere

\end{proof}

\subsubsection*{Proof of Lemma \ref{lem:jacobian3}}

Throughout, replace instances of $p_i$ with $q_{i-1}$, setting $q_{-1} = p_0$. We make repeated use of the expressions
\[q_{i + 1} = a_{i + 1} h(q_i) + q_{i-1} \, , \]
\[k_{i + 1} = \left(k_i + a_{i + 1} h'(q_i)\right)^{-1} \, . \]
Above we use the convention that the RHS defining $k_{i + 1}$ is zero if $k_i = \infty$ and is infinite if the parenthetical term is zero, consistent with the actual projective process for $(F^n_\uo)$. 

\paragraph{Part (a). }
  It is convenient to compute in the exterior algebra $\Lambda^3 \left({T^*}(P \Oc) \right)$ over the {cotangent} bundle ${T^*}(P \Oc)$. Recalling that $p_3 = q_2$, we see that 
  \[d q_3 \wedge d q_2 \wedge d k_3 = \left(\det D\hat H\right) d a_1 \wedge d a_2 \wedge d a_3 \, . \]
  To start, the form of $q_3$ gives
  \[d q_3 = a_3 h'(q_2) dq_2 + h(q_2) da_3 + d q_1 \,. \]
  The $dq_2$ term drops out. Similarly, 
  the $d q_2$ term in the expression of $k_3 = (k_2 + a_3 h'(q_2))^{-1}$ drops out. Combining, 
  \begin{align} d q_3 \wedge d q_2 \wedge d k_3 & = \left(h(q_2) d a_3 + d q_1\right) \wedge d q_2 \wedge \left(
    \frac{\partial k_3}{\partial a_3}da_3+\frac{\partial k_3}{\partial k_2}dk_2
  \right) 
\end{align}
Since $q_1, q_2$ and $k_2$ depend only on $a_1, a_2$, we have $d q_1 \wedge d q_2 \wedge dk_2 = 0$, leaving
\begin{align}
  d q_3 \wedge d q_2 \wedge d k_3 & = 
    		\left(\frac{\partial k_3}{\partial k_2} h(q_2)\right)da_3\wedge dq_2\wedge dk_2 +\left(\frac{\partial k_3}{\partial a_3}\right) dq_1\wedge dq_2\wedge da_3 \, . 
\end{align}
From here, the desired form of $\det D \hat H$ follows on plugging in the expressions for $dq_2, dq_1$ and $d k_2$ and resolving the partial derivatives present. 


\paragraph{Part (b). } Assume now that $q_0 \notin \mathcal{Z}$. Let us agree to call a set $K \subset [A - \epsilon, A + \epsilon]^3$ \emph{generic} if it is of full Lebesgue measure. Note that a generic set in this sense is automatically dense. We will also at times refer to a `generic set of $a_i$', $i = 1, 2, 3$, with the same meaning. 

For any $(q_0, p_0, k_0)$ our expression $\det D \hat H = M_0 (a_2 M_1 + M_2 {+M_3})$ is meromorphic as a function of $(a_1, a_2, a_3)$ in $\C^3$, expressible as a ratio of holomorphic functions. So long as neither the numerator or denominator is identically zero, it will hold that for any given $(q_0, p_0, k_0) \in P \Oc$, $\det D\hat H$ is nonvanishing on an open, generic set in $[A - \epsilon, A + \epsilon]^3$, hence $\hat H_* (da_1 da_2 da_3)$ is absolutely continuous with respect to $dq_3 dp_3 dk_3$. Thus, for Lemma \ref{lem:jacobian3}(b) it suffices to check $\det D \hat H_{(q_0, p_0, k_0)}$ is nondegenerate (not identically zero or infinity) for all $(q_0, p_0, k_0) \in P \Oc$. 
Note that to check nondegeneracy, we are permitted to sample $(a_1, a_2, a_3)$ outside the noise cube $[A - \epsilon, A + \epsilon]^3$. 

To start, we treat the case $h'(q_0) = 0$ and $k_0 = 0$. Here, we have automatically that $k_1 = \infty, k_2 = 0$ and $k_3 = 1 / (a_3 h'(q_2))$; from here it is not hard to check that 
\[
\det D \hat H = - \frac{h(q_0) h(q_1)}{a_3^2 h'(q_2)} \, , 
\]
while nondegeneracy holds since $q_0 \notin \mathcal{Z}$ and $h(q_1), h'(q_2) \neq 0$ generically. 

Next, assume \emph{either}  
\[h'(q_0) \neq 0 \qquad \text{ or } \qquad k_0 \neq 0 \, ,  \]
allowing $k_0 = \infty$. We first check that $(a_1, a_2, a_3) \mapsto a_2 M_1 + M_2 + M_3$ is nondegenerate. In either case, we may fix $a_1$ such that (i) $k_1 = (a_1 h'(q_0) + k_0)^{-1}$ is finite and (ii) $h(q_1), h'(q_1) \neq 0$. Next, let $a_2$ be taken along a subsequence $\to \infty$ fixing a value of $q_2$ modulo 1 with $h(q_2), h'(q_2) \neq 0$. Along this sequence, 
\[
k_2 = (a_2 h'(q_1) + k_1)^{-1} \approx a_2^{-1} \, , 
\]
hence $|a_2 M_1| \lesssim a_2^{-1} \to 0$ and $|M_2|\lesssim  a_2^{-1} \to 0$, while $M_3 = - h(q_1) r(q_2)$ remains bounded away from zero. It follows that $a_2 M_1 + M_2 + M_3$ is nondegenerate. 
From here it remains to check $(a_1, a_2, a_3) \mapsto k_3^2 h(q_0) h(q_2)$ is nondegenerate; this follows on noting that with our preparations from earlier, $h(q_2)$ and $h(q_0)$ are finite and nonzero, while $k_3$ may be taken finite and nonzero on adjusting $a_3$.

\paragraph{Part (c). } We refer to $(a_1, a_2, a_3) \in \mathcal{S}_{\rm adm} \cap \hat H^{-1}(q_3, p_3, k_3)$ as \emph{admissible}. A nonnegative real value will be referred to as $O(A)$ if it is bounded $\leq C A$, while an $O(1)$ quantity is {merely} bounded $\leq C$; in either case, the constant $C$ may depend only on $h$ and is uniform over allowed values of $A, \epsilon$. 

Recall that our assumptions imply $h(q_0), h(q_1), h(q_2) = h(p_3)$ are all nonzero. Below, we emphasize that $\T$ is parametrized by $[0,1)$. 
\begin{claim}
  There exists a set $\mathfrak{S} \subset \Z^3$ of cardinality $O(A)$, depending only on $q_0, p_0, q_3, p_3$, with the following property: 
  For any $\hat q_1 \in \T \setminus \mathcal{Z}$, there are at most $|\mathfrak{S}|$-many admissible $(a_1, a_2, a_3)$ such that $q_1 = \hat q_1$, while each such solution is determined by a unique tuple $(\ell_1, \ell_2, \ell_3) \in \mathfrak{S}$ such that 
  \begin{align}\label{eq:replaceAiClaim3}
  \begin{cases}
      \hat q_1 + \ell_1  = q_{-1} + a_1 h(q_0) \\ 
  q_2 + \ell_2 = q_0 + a_2 h(\hat q_1)  \\ 
  q_3 + \ell_3  = \hat q_1 + a_3 h(q_2)   \,. 
  \end{cases}
\end{align}
\end{claim}
\begin{proof}[Proof of Claim]
  The first and third relations in \eqref{eq:replaceAiClaim3} force $\ell_1, \ell_3$ to sit in intervals of length $O(1)$, while as $\hat q_1$ ranges over $\T \setminus \mathcal{Z}$ the integer {$\ell_2$} is confined to an interval of length $O(A)$; the bound on $\mathcal{S}$ now follows. 
\end{proof}

From the Claim, and on replacing the $a_i$ using \eqref{eq:replaceAiClaim3}, it follows that the number of admissible solutions does not exceed the number of solutions $(\hat q_1, k_1, k_2)$ to the system
\begin{align}\label{eq:solveHatQ13}
\begin{cases}
  k_1^{-1} = k_0 + r(q_0) (\hat q_1 - q_{-1} + \ell_1) \, , \\ 
  k_2^{-1} = k_1 + r(\hat q_1) (q_2 - q_0 + \ell_2) \, , \\ 
  k_3^{-1} = k_2 + r(q_2) (q_3 - \hat q_1 + \ell_3) \, .
\end{cases}
\end{align}
as $(\ell_1, \ell_2, \ell_3)$ ranges over the $O(A)$ possible values in $\mathfrak{S}$. To complete the proof, then, it suffices to check that for each fixed $(\ell_1, \ell_2, \ell_3)$, there are $O(1)$  solutions $(\hat q_1, k_1, k_2)$ to \eqref{eq:solveHatQ13}.

Counting solutions thus devolves into casework we discuss below. 

\begin{itemize}
  \item[(i)] $k_0 = \infty, k_3 = 0$
  
  Here, the first and third relations of \eqref{eq:solveHatQ13} are vacuous: $k_1 = 0, k_2 = \infty$, and we are left with the sole relation
  \[0 = r(\hat q_1) (q_2 - q_0 + \ell_2) \,. \]
  Since $q_2 - q_0 = p_3 - q_0 \in (-1,1) \setminus \{ 0\}$, it follows that $h'(\hat q_1) = 0$, which has $O(1)$ solutions. 
\end{itemize}

{
Set $x=\hat q_1$ and
\[
c=q_2-q_0+\ell_2=p_3-q_0+\ell_2\ne0.
\]
The last inequality follows from
$p_3-q_0\in(-1,1)\setminus\{0\}$ and $\ell_2\in\mathbb Z$.
The equations below reduce to
\begin{equation}\label{eq:finalRedux3}
P_2(x)h'(x)=P_1(x)h(x),
\qquad
\deg P_2\le2,\quad \deg P_1\le1,
\end{equation}
where $P_2,P_1$ are real polynomials in $x$, specified below,
and are not both identically zero.
The uniform zero-count bound below gives a bound depending
only on $h$ for the number of solutions of (20).

When $k_0\ne\infty$, put
\[
L(x)=k_0+r(q_0)(x-q_{-1}+\ell_1),
\]
and when $k_3\ne0$, put
\[
U(x)=k_3^{-1}-r(q_2)(q_3-x+\ell_3).
\]
Both are affine polynomials.
Whenever it is defined, $U\not\equiv0$.
Indeed, an identity would give
$r(q_2)=0$ and $k_3^{-1}=0$,
contrary to $k_3\in\mathbb R\setminus\{0\}$.
}

 \begin{itemize}
  
  \item[(ii)] {$k_0=\infty$, $k_3\in\mathbb R\setminus\{0\}$.
  
  The first relation gives $k_1=0$, and $k_2$ is finite and nonzero. The remaining equations are
  \begin{align}
    \begin{cases}
        k_2^{-1}=c\,r(x), \\ 
        k_2=U(x).
    \end{cases}
  \end{align}
  Thus
  \[
  cU(x)h'(x)=h(x),
  \]
  which has the form \eqref{eq:finalRedux3}, with $P_1=1$.
  }
 
  


  \item[(iii)] 
  {$k_0\ne\infty$, $k_3=0$.
  
  Here $k_2=\infty$, so $k_1$ is finite and nonzero. We have
  \begin{align}
    \begin{cases}
  k_1^{-1}=L(x),\\
  0=k_1+c\,r(x). 
    \end{cases}
  \end{align}
  Multiplying the second relation by $L(x)h(x)$ gives
  \[
  cL(x)h'(x)=-h(x),
  \]
  which has the form \eqref{eq:finalRedux3}, with $P_1=-1$. 
  }
 
  


    


  \item[(iv)] {$k_0\ne\infty$, $k_3\in\mathbb R\setminus\{0\}$.

  The first and third relations give $k_1^{-1}=L(x)$ and $k_2=U(x)$. The second relation, written in homogeneous projective coordinates, gives
  \[
  U(x)\bigl(1+c\,r(x)L(x)\bigr)=L(x),
  \]
  and hence
  \[
  cL(x)U(x)h'(x)=\bigl(L(x)-U(x)\bigr)h(x).
  \]
  This also holds when $L(x)=0$. Then $k_1=\infty$ and $k_2=U(x)=0$. Since $U\not\equiv0$, the polynomials $cLU$ and $L-U$ cannot both be identically zero. We again obtain \eqref{eq:finalRedux3}.
  }
  
  
\end{itemize}

To complete the proof of Lemma \ref{lem:jacobian3}(c) it suffices to check the following.  

\begin{lemma}\label{lem:rootCount3}
  Let $h$ be a nonconstant, real-valued, $1$-periodic trigonometric polynomial. Let $m \geq 1$. 
  {There exists $N = N_{h, m}<\infty$ such that, for every pair of real polynomials $P_2,P_1$ with (i) $\deg P_i\leq m$ and (ii) at least one of $P_1, P_2$ are not $\equiv 0$, the equation 
  \begin{align}\label{eq:fewnomial}P_2(x)h'(x)=P_1(x)h(x)  \end{align}
  has at most $N$ solutions $x\in[0,1)$.
  }
\end{lemma}

\begin{proof}[Proof of Lemma \ref{lem:rootCount3}]

To begin, observe that for the allowed pairs of polynomials $P_1, P_2$ in our setup, $P_2 h' - P_1 h \not\equiv 0$ since $h, h'$ are 1-periodic. It now follows from analyticity that the roots of $P_2 h' - P_1 h$ are isolated for any such $P_1, P_2$. 

We proceed by contradiction: assume that there exists a sequence $(P_{1,n}, P_{2,n})_{n \geq 1}$ of allowed polynomials (real, not both $\equiv 0$, degree $\leq m$) for which $P_{2,n} h' - P_{1,n} h$ has at least $n$ roots in $[0,1)$. Normalizing, we can assume the $2m + 2$ coefficients of $P_{1,n}, P_{2,n}$ sit on the unit sphere $S^{2m+1}$; by compactness, we can extract a subsequence $n_k$ for which $P_{1, n_k}, P_{2, n_k}$ converge to polynomials $P_{1, \ast}, P_{2, \ast}$ of degree $\leq m$. Let $G = P_{2,\ast} h' - P_{1,\ast} h, G_k = P_{2,n_k} h' - P_{1, n_k} h$ and note that, as above, $G, G_k \not\equiv 0$. 

Fix a compact rectangle $R$ containing $[0,1]$ in its interior for which $G$ is nonvanishing on $\partial R$. It follows from uniform convergence and Rouch\'e's Theorem that $G, G_k$ have the same number of roots in $R$ for all $k$ sufficiently large. This is a contradiction, since $G_k$ is assumed to have $n_k \to \infty$ roots on $[0,1)$. \qedhere

\end{proof}

\begin{remark}[Multiple allowed profiles]\label{rmk:multiProfile3}
For a finite profile family $\{ h_1, h_2, \dots, h_k\}$, condition on $(J_1,J_2,J_3) \in \{ 1, \dots, k\}^3$ and replace $h(q_i), h'(q_i), \dots$ by $h_{J_{i + 1}}(q_i), h'_{J_{i + 1}}(q_i), \dots$. The bad-set, determinant, and multiplicity estimates above remain uniform. In particular, Lemma \ref{lem:rootCount3} is applied to $h = h_{J_2}$ to control solutions $\hat q_1$ in the proof of Lemma \ref{lem:jacobian3}(c).  All proofs go through after averaging one last time w.r.t. $J_1, J_2, J_3${.}


\end{remark}

{\color{blue}

}

\section{Mixing rates and neutral stationary points} \label{sec:mixing} 


We now turn to checking slow mixing (Theorem \ref{thm:slowMix1}) in the presence of almost-sure neutral fixed points. 
In what follows, $B_p(r)$ is the geodesic ball of radius $r > 0$ centered at $p \in {\T^d}$. 

{
\begin{lemma}\label{lem:neutralFP}
    Let $F_1, F_2, \dots$ be a sequence of $C^2$ diffeomorphisms of $\T^d$ and assume that there exist $p \in \T^d$, $K \geq 2$, and $M,r_* > 0$ such that for all $z \in B_p(r_*)$ and all $i \geq 1$, 
    \[
        F_i(z) = z + G_i(z) \, , \qquad |G_i(z)| \leq M |z - p|^K \, . 
    \]
    Then there exist $\e_0 = \e_0(K,M,r_*) > 0$ and $C=C(K,M)>0$ such that for all $\e \in (0,\e_0)$ and $n \geq 1$,
    \begin{align}\label{eq:preimageControl}
        (F_n \circ \dots \circ F_1)^{-1}
        B_p\left(\left[\e^{-(K-1)}+C n\right]^{-\frac{1}{K-1}}\right)
        \subset B_p(\e) \,.
    \end{align}
    One can take $C=(K-1) 2^K M$. In particular, for fixed $\e$, the radius on the left is of order $n^{-1/(K-1)}$.
\end{lemma}
\begin{proof}[Proof sketch]
    Write $g_i=F_i^{-1}$. Choose $R<\min\{r_*,1/4\}$ so small that $MR^{K-1}\leq 1/2$, and set $\e_0=R/2$.
    For $z\in\partial B_p(R)$, the hypothesis gives
    $\dist(F_i z,p)\geq R-MR^K\geq R/2$.
    Since $F_i$ is a homeomorphism fixing $p$, it follows that
    $B_p(R/2)\subset F_i(B_p(R))$.
    Thus, if $z\in B_p(\e_0)$ and $w=g_i z$, then $w\in B_p(R)$ and
    \[
        |z-p|\geq |w-p|-M|w-p|^K\geq \tfrac12|w-p|.
    \]
    Consequently, with $\hat C=2^K M$, for every $i$ and $z\in B_p(\e_0)$,
    \[
        \dist(g_i z,p)\leq \dist(z,p)+\hat C\dist(z,p)^K = \varphi(\dist(z,p)) \, , 
    \]
    where $\varphi(a) := a + \hat C a^K$ is increasing on $(0,\infty)$. 

    Put $C = (K-1) \hat C = (K-1) 2^K M$ and 
    \[
        r_n:=\left[\e^{-(K-1)}+Cn\right]^{-\frac1{K-1}},
        \qquad n\geq0.
    \]
    It suffices to show that $\varphi^n(r_n)\leq\e$ for all $n\geq0$.
    We prove this by induction. The case $n=0$ is immediate since $r_0=\e$.
    For the induction step, observe that
    \[
        \frac{r_n}{r_{n+1}}
        =\left(1-C r_{n+1}^{K-1}\right)^{-\frac1{K-1}}
        \geq 1+\frac{C}{K-1}r_{n+1}^{K-1}
        =1+\hat C r_{n+1}^{K-1},
    \]
    using $(1-t)^{-1/(K-1)}\geq 1+t/(K-1)$ for $0\leq t<1$.
    Hence $\varphi(r_{n+1})\leq r_n$, and monotonicity gives
    \[
        \varphi^{n+1}(r_{n+1})\leq\varphi^n(r_n)\leq\e.
    \]
    Applying the common bound $\varphi$ successively to $g_n,g_{n-1},\dots,g_1$
    proves \eqref{eq:preimageControl}; all intermediate distances remain below
    $\e<\e_0$.
\end{proof}
}

{
\begin{proposition}\label{prop:lowerBoundMixCoeff}
    Assume the hypotheses of Lemma \ref{lem:neutralFP} and suppose in addition that each $F_i$ preserves Lebesgue measure. Write
    \[
        F^n=F_n\circ\dots\circ F_1,
    \]
    and let $C,\e_0$ be as in that lemma. Fix $\e\in(0,\e_0)$ and let $G\in L^2(\T^d;\R)$ be a mean-zero scalar such that $G\geq c>0$ almost everywhere on $B_p(\e)$.
    Then, for every $s>0$, there exists $b_{d,s}>0$, depending only on $d,s$, such that for all $n\geq1$,
    \begin{align}\label{eq:neutralSobolevLowerBound}
        \|G\circ(F^n)^{-1}\|_{\dot H^{-s}}
        \geq b_{d,s}\,c\,
        \left[\e^{-(K-1)}+Cn\right]^{-\frac{d/2+s}{K-1}}.
    \end{align}
    In particular, for any continuous mean-zero scalar $G$ with $G(p)\neq0$,
    \[
        \|G\circ(F^n)^{-1}\|_{\dot H^{-s}}
        \gtrsim n^{-\frac{d/2+s}{K-1}},\qquad n\geq1,
    \]
    with an implicit constant depending on $d,s,K,M,r_*,p,G$, but not on the particular sequence $(F_i)$. Thus the estimate holds pathwise for random maps satisfying the same uniform hypotheses.
\end{proposition}

\begin{proof}
    Set $G_n=G\circ(F^n)^{-1}$ and
    \[
        r_n=\left[\e^{-(K-1)}+Cn\right]^{-\frac1{K-1}}.
    \]
    Lemma \ref{lem:neutralFP} gives $(F^n)^{-1}B_p(r_n)\subset B_p(\e)$, so
    $G_n\geq c$ almost everywhere on $B_p(r_n)$. 

    Fix a nonnegative $\rho\in C_c^\infty(B_0(1))$ with $\int_{\R^d}\rho\,dz=1$.
    For $q\in\T^d$ and $0<r<1/4$, define the periodic bump
    \[
        \rho_{r,q}(z)=r^{-d}\rho\big(r^{-1}(z-q)\big),
    \]
    using local coordinates on $B_q(r)$ and extending by zero outside that ball.
    For every $S>0$, the usual Sobolev scaling gives
    \begin{align}\label{eq:bumpSobolevNorm}
        \|\rho_{r,q}-1\|_{\dot H^s}
        \approx_{d,\rho,S} r^{-(d/2+s)},
        \qquad 0\leq s\leq S,
    \end{align}
    uniformly in $r,q$. 

    Using that $\rho_{r_n, p} - 1$ has mean zero, that $\rho_{r_n, p}$ is supported on $B_p(r_n)$, and that $G_n \geq c$ on $B_p(r_n)$, we conclude
    \begin{align*}
        \|G_n\|_{\dot H^{-s}}
        &\geq
        \frac{\left|\int_{\T^d}G_n(z)(\rho_{r_n,p}(z)-1)\,dz\right|}
        {\|\rho_{r_n,p}-1\|_{\dot H^s}} \\
        &=\frac{\int_{\T^d}G_n(z)\rho_{r_n,p}(z)\,dz}
        {\|\rho_{r_n,p}-1\|_{\dot H^s}} \\
        &\geq b_{d,s}\,c\,r_n^{d/2+s}.
    \end{align*}
    Plugging in for $r_n$ proves \eqref{eq:neutralSobolevLowerBound}.

\end{proof}

}

{
\begin{proof}[Proof of Theorem \ref{thm:slowMix1}]
    Apply Proposition \ref{prop:lowerBoundMixCoeff} to the physical half-step shear maps
    \[
        S_{2i-1}(x,y)=(x,y+a_{2i-1}h(x)),\qquad
        S_{2i}(x,y)=(x+a_{2i}h(y),y).
    \]
    These maps preserve Lebesgue measure and fix $p=(1/4,1/4)$.
    Since $h(1/4+u)=\sin^2(2\pi u)\leq4\pi^2u^2$ and $|a_i|\leq A+\e<2A$, their local displacements satisfy
    \[
        |S_i(z)-z|\leq 8\pi^2 A\,|z-p|^2
    \]
    on a common neighborhood of $p$, uniformly in $i$ and the noise realization.
    Thus we may take $d=2$, $K=2$, and $M=8\pi^2 A$ in that proposition.
    As $\varphi_\omega^n=S_{2n}\circ\dots\circ S_1$ and $g_0(p)\neq0$, its conclusion at $2n$ steps gives
    \[
        \|g_0\circ(\varphi_\omega^n)^{-1}\|_{H^{-s}}
        \gtrsim_{s,A,g_0}(2n)^{-(1+s)}
        \gtrsim_{s,A,g_0}n^{-(1+s)}
    \]
    for every noise realization. Absorbing the factor $2^{-(1+s)}$ into $c_s(A)$ (with $g_0$ fixed) proves the claim.
\end{proof}
}

\bibliographystyle{abbrv}
\bibliography{bibliography}

\end{document}